\documentclass[a4paper, 11pt, reqno]{amsart}
\usepackage{amsthm, amsmath, amssymb, mathtools, microtype, lmodern, fullpage}

\usepackage[english]{babel}
\usepackage[utf8]{inputenc}
\usepackage{booktabs}
\usepackage[T1]{fontenc}
\usepackage{float}
\renewcommand{\arraystretch}{1}
\usepackage{amsthm, amsmath, amssymb, amstext, amscd, amsfonts, amsbsy, amsxtra}
\usepackage{enumerate, enumitem, mathtools, mathrsfs, lmodern, microtype}

\setlist{nosep}
\setlist{noitemsep}
\numberwithin{equation}{section}

\usepackage{amsrefs}

\theoremstyle{plain}
\newtheorem{theorem}{Theorem}[section]
\newtheorem{proposition}[theorem]{Proposition}
\newtheorem{lemma}[theorem]{Lemma}
\newtheorem{corollary}[theorem]{Corollary}

\theoremstyle{definition}
\newtheorem{definition}[theorem]{Definition}

\theoremstyle{remark}

\theoremstyle{remark}

\DeclareMathOperator{\sgn}{sgn}
\DeclareMathOperator{\SL}{SL}

\makeatletter
\renewcommand{\pod}[1]{\allowbreak
  \if@display\mkern10mu\else\mkern8mu\fi(#1)}
\makeatother

\usepackage{hyperref}

\title[On an eleventh order Mock Theta Conjecture of Garvan]{On an eleventh order Mock Theta Conjecture of Garvan}
\author{Patrick Nasri-Roudsari}
\address{Department of Mathematics and Computer Science, Division of Mathematics, University of Cologne, Weyertal 86--90, 50931 Cologne, Germany}
\email{dnasriro@uni-koeln.de}
\date{\today}

\begin{document}
\raggedbottom
\begin{abstract}
We prove five identities related to higher order mock theta functions, Dyson ranks modulo \(11\), and coefficients of certain hypergeometric series. These identities include an eleventh order mock theta conjecture of Garvan. We use the theory of Röhrig and Zwegers to complete the underlying polynomial-weighted indefinite theta series that occur in the identities. When we combine these completions with the rank-related functions, the nonholomorphic terms cancel. This leaves identities between weakly holomorphic modular forms. We complete the proof by the valence formula.
\end{abstract}
\subjclass[2020]{11F37 (Primary); 11F27, 11P84 (Secondary)}
\keywords{Mock theta functions, indefinite theta series,
Dyson rank, partition identities}
\maketitle
\section{Introduction}
In his last letter to Hardy in 1920, Ramanujan introduced a new class of functions, called mock theta functions \cite[p. 220]{BR95}. He gave 17 examples of orders three, five and seven and wrote down different relations between them. Andrews and Garvan \cite{AG89} studied ten of the fifth order identities and called them the mock theta conjectures. Throughout we assume that $|q|<1$. To give an example, Ramanujan defined the fifth order functions
\begin{equation*}
f_0(q) := \sum\limits_{n=0}^\infty \frac{q^{n^2}}{(-q;q)_n}, \quad 
f_1(q) := \sum\limits_{n=0}^\infty \frac{q^{n(n+1)}}{(-q;q)_n}
\end{equation*}
where for $n \in \mathbb{N} \cup \{ \infty \}$
\begin{equation*}
(a;q)_n := \prod\limits_{j=0}^{n-1} \left(1-aq^j \right)
\end{equation*}
is the usual q-Pochhammer symbol. If we set
\begin{equation*}
M(r,q) := \sum\limits_{n=1}^\infty \frac{q^{n(n-1)}}{(q^r;q)_n (q^{1-r};q)_n}
\end{equation*}
for $0<r<1$, then two of the conjectures read
\begin{equation*}
\begin{aligned}
&f_0(q) = -2q^2 M\left( \frac{1}{5},q^{10} \right) + \theta_4\left(0,q^5\right) G(q), \\
&f_1(q) = -2q^3 M \left( \frac{2}{5}, q^{10} \right) + \theta_4 \left( 0,q^5 \right) H(q), \\
\end{aligned}
\end{equation*}
where $\theta_4$ is a Jacobi theta function defined by
\begin{equation*}
\theta_4 (z,q) := \sum\limits_{n=-\infty}^\infty (-1)^n e^{2\pi i n z} q^{n^2}
\end{equation*}
and $G$ and $H$ are the Rogers--Ramanujan functions defined by
\begin{equation*}
G(q) := \sum\limits_{n=0}^\infty \frac{q^{n^2}}{(q;q)_n}, \quad
H(q) := \sum\limits_{n=0}^\infty \frac{q^{n(n+1)}}{(q;q)_n}.
\end{equation*}
Hickerson proved the fifth order identities \cite{H88a} and established analogues in the seventh order case \cite{H88b}. 

The mock theta conjectures also have an arithmetic interpretation through the Dyson rank, which was introduced by Dyson \cite{Dys44}. The Dyson rank of a partition is defined as the largest part minus the number of parts and we denote the number of partitions of $n$ with rank congruent to $r$ modulo $t$ by $N(r,t,n)$. Dyson introduced this in order to explain Ramanujan's partition congruences modulo five and seven. Andrews and Garvan \cite{AG89} expressed the fifth order conjectures in terms of the Dyson rank. 

In 2002, Zwegers \cite{Zwe02} discovered that various mock theta functions can be completed to real-analytic modular forms by adding certain nonholomorphic parts. Bringmann and Ono \cite{BO10} developed the modular theory of the rank generating function at roots of unity. They reduced the fifth order conjectures to identities between modular forms jointly with Rhoades \cite{BOR08}. Andersen later gave another proof of the fifth and seventh order conjectures via vector-valued modular forms \cite{And16,And17}. 

We study analogous identities of order 11. Zagier \cite{Zag09} described higher order mock theta functions that generalize Ramanujan's examples. We look at his order eleven examples and call the coefficients $\phi_a(n)$ for $a=1,\hdots,5$ defined in \eqref{eq:2MuaPhiaDef}. Garvan \cite{GarvanCBMS2022} conjectured a relation between $\phi_a(n)$, ranks modulo 11, and coefficients $\mu_a(n)$ that arise from a certain Hecke--Rogers type sum defined in \eqref{eq:2MuaPhiaDef}. Let $p(n)$ denote the number of partitions of $n$ and we write $N_r (n) := N(r,11,n)$. We prove his conjecture.
\begin{theorem}
\label{thm:MainThm}
For $\mu_a$ and $\phi_a$ as in \eqref{eq:2MuaPhiaDef} and $n\geq 0$, the following identities hold:
\begin{equation*}
\begin{aligned}
\mu_1(n)
&= \frac{1}{12}\left(
11N_0(11n-1)
+22N_1(11n-1)
+22N_2(11n-1)
-5p(11n-1)
-2\phi_1(n)
\right), \\[0.5em]
\mu_2(n)
&= \frac{1}{12}\left(
11N_0(11n)
-p(11n)
-2\phi_2(n)
\right), \\[0.5em]
\mu_3(n)
&= \frac{1}{12}\left(
22N_4(11n-2)
+22N_5(11n-2)
-4p(11n-2)
-2\phi_3(n)
\right), \\[0.5em]
\mu_4(n)
&= \frac{1}{12}\left(
22N_5(11n-7)
-2p(11n-7)
-2\phi_4(n)
\right), \\[0.5em]
\mu_5(n)
&= \frac{1}{12}\left(
11N_0(11n-15)
+22N_1(11n-15)
-3p(11n-15)
-2\phi_5(n)
\right).
\end{aligned}
\end{equation*}
We corrected the missing constant term in the definition of $\phi_2$ of Garvan's original conjecture \cite{GarvanCBMS2022}.
\end{theorem}
To prove Theorem \ref{thm:MainThm}, we show that the nonholomorphic parts cancel and thus, we can reduce the mock theta identities to identities between modular forms. Then it suffices to check equality of finitely many Fourier coefficients. 

The main work is to construct the completion of a polynomial weighted indefinite theta series using the theory of Röhrig and Zwegers \cite{RoehrigZwegers2022}. We combine this with the theory of Garvan and Sarma \cite{GarvanSarma2024} who built on the theory of Bringmann and Ono \cite{BO10} for the rank generating function. To identify the rank terms, we use rank dissections modulo 11 by Borozenets \cite{Borozenets2024}. 

In Section 2 we introduce our objects of study. Section 3 reduces Theorem \ref{thm:MainThm} to Theorem \ref{thm:L=R}. In Section 4 we prove Theorem \ref{thm:L=R} by completing the series and proving modular properties. To finish we calculate cusp orders and apply the valence formula. 
\subsection*{Acknowledgements}
I am grateful to my advisor, Kathrin Bringmann, for suggesting this project and for guidance throughout. I would also like to thank Andreas Mono for valuable feedback on my notes. Furthermore, I thank Jonathan G. Bradley-Thrush, Frank Garvan, Jayashree Kalita, and Larry Rolen for helpful discussions.
\section{Preliminaries and results}
\subsection{Modular forms}
We recall basic definitions and properties of modular forms, see \cite[Ch.~1]{DiamondShurman2005}. For notation, let 
\begin{equation*}
\mathbb{H} := \left\{ \tau \in \mathbb{C} \mid \mathrm{Im} (\tau) > 0 \right\},  \quad  
q := e^{2\pi i \tau}, \quad
e(x) := e^{2\pi i x }. 
\end{equation*}
The group
\begin{equation*}
\SL_2 \left( \mathbb{Z} \right)
:= \left\{ \begin{pmatrix}
a & b \\
c & d \\
\end{pmatrix} \mid a,b,c,d \in \mathbb{Z}, ad-bc = 1 \right\}
\end{equation*}
acts on $\mathbb{H}$ by $ \gamma \tau = \frac{a\tau +b}{c\tau +d}$ for $\gamma = \begin{psmallmatrix}
a & b \\
c & d \\
\end{psmallmatrix}$ and is generated by
\begin{equation}
\label{eq:2ST}
T := \begin{pmatrix}
1 & 1 \\
0 & 1 \\
\end{pmatrix}, \quad  
S := \begin{pmatrix}
0 & -1 \\
1 & 0 \\
\end{pmatrix}.
\end{equation} 
We will encounter different congruence subgroups of $\SL_2 \left( \mathbb{Z} \right)$ which are given by
\begin{equation}
\label{eq:2CongSub}
\begin{aligned}
&\Gamma(N) := \left\{ \gamma \in \SL_2 \left( \mathbb{Z} \right) \mid \gamma \equiv I \pmod{N}
 \right\}, \\
&\Gamma_0(N) := \left\{ \begin{pmatrix}
a & b \\
c & d \\ \end{pmatrix} \in \SL_2 \left( \mathbb{Z} \right) \mid c \equiv 0 \pmod{N} 
 \right\}, \\
&\Gamma_1(N) := \left\{ \begin{pmatrix}
a & b \\
c & d \\ \end{pmatrix} \in \Gamma_0 (N) \mid a \equiv d \equiv 1 \pmod{N}
 \right\}. \\
\end{aligned}
\end{equation} 
For $f: \mathbb{H} \to \mathbb{C}, k\in \frac{1}{2} \mathbb{Z}$ and $\gamma = \begin{pmatrix}
a & b \\
c & d \\
\end{pmatrix} \in \SL_2 \left(\mathbb{Z} \right)$, we define the slash operator $\mid_k$ by
\begin{equation*}
\left(f |_k \gamma \right)(z) = \left( cz+d \right)^{-k} f\left(\gamma z \right)
\end{equation*}
where we use the principal branch for non-integral weight.
Let $\Gamma$ denote a finite index subgroup of $\SL_2 \left(\mathbb{Z} \right)$. Let $j(\gamma,\tau) = c\tau + d$ for $\gamma = \begin{pmatrix}
a & b \\
c & d \\
\end{pmatrix}$, then a map $\nu: \Gamma \to \{z\in \mathbb{C} \mid |z|=1 \}$ is called a multiplier system of weight $k$ on $\Gamma$, if 
\begin{equation*}
\nu(\gamma_1 \gamma_2) j(\gamma_1 \gamma_2, \tau)^k = \nu(\gamma_1) \nu(\gamma_2) j(\gamma_1, \gamma_2 \tau)^k j(\gamma_2, \tau)^k
\end{equation*}
holds for all $\gamma_1,\gamma_2 \in \Gamma$. We only consider multiplier systems of finite order.
\begin{definition}
A function $f: \mathbb{H} \to \mathbb{C}$ is called:
\begin{enumerate}
\item[(i)] Weakly modular of weight $k$ and multiplier $\nu$ on $\Gamma$ if $f|_k \gamma = \nu(\gamma) f$ holds for every $\gamma\in \Gamma$,
\item[(ii)] modular form if it is weakly modular, holomorphic on $\mathbb{H}$ and $f |_k \sigma$ is bounded for every $\sigma\in \SL_2 \left( \mathbb{Z} \right)$ as $\mathrm{Im}(\tau)  \to \infty$,
\item[(iii)] weakly holomorphic modular form if it is weakly modular, holomorphic on $\mathbb{H}$ but only meromorphic at the cusps. 
\end{enumerate}
\end{definition}
The cusps are the $\Gamma$-orbits in $\mathbb{Q} \cup \{ \infty \}$. For any cusp $\mathfrak{a}$ we can choose $\sigma_{\mathfrak{a}} \in \SL_2 \left( \mathbb{Z} \right)$ such that $\sigma_{\mathfrak{a}} \infty =\mathfrak{a}$. Then $f$ being meromorphic at $\mathfrak{a}$ means that we have a Fourier expansion
\begin{equation*}
\left( f |_k \sigma_{\mathfrak{a}} \right) (\tau)
= \sum\limits_{n \geq n_0} c_{\mathfrak{a}} (n) e\left( \frac{n+\kappa_\mathfrak{a}}{\omega_\mathfrak{a}} \tau \right)
\end{equation*}
where $\omega_\mathfrak{a}$ is the width of the cusp $\mathfrak{a}$ and $\kappa_\mathfrak{a} \in \mathbb{Q}$. The order of $f$ at $\mathfrak{a}$ is denoted by
\begin{equation}
\label{eq:ORDord}
\mathrm{ord}(f;\mathfrak{a}) := \frac{n_0+\kappa_\mathfrak{a}}{\omega_\mathfrak{a}}, \quad \mathrm{ORD}(f;\mathfrak{a}) := n_0 + \kappa_\mathfrak{a}.
\end{equation}
From \cite[p.~929-930]{ChoKooPark2009} we have
\begin{lemma}
\label{lm:Gamma11Cusps}
For $\Gamma_1 (11)$ defined in $\eqref{eq:2CongSub}$ the cusps are given by $\infty, \frac{2}{11}, \frac{3}{11}, \frac{4}{11}, \frac{5}{11}$ of width $1$ and $0,\frac{1}{2}, \frac{1}{3}, \frac{1}{4}, \frac{1}{5}$ of width $11$. 
\end{lemma}
To prove vanishing of certain weakly holomorphic modular forms we use the valence formula, see \cite[Thm.~4.1.4]{Rankin1977}.
\begin{theorem}
\label{thm:valenceFormula}
Let $f$ be a nonzero weakly holomorphic modular form of integral weight $k$ on $\Gamma_1 (11)$ with respect to some multiplier. Then we have
\begin{equation*}
\sum\limits_{\tau \in \Gamma_1(11) \backslash \mathbb{H}} \mathrm{ord}_{\tau}(f) + \sum\limits_{\mathfrak{a}} \mathrm{ORD}(f;\mathfrak{a}) = 5k
\end{equation*}
where the second sum is over all cusps of $\Gamma_1 (11)$ and $\mathrm{ord}_\tau$ denotes the usual analytic order.
\end{theorem}
A classical example of a modular form is Dedekind's eta function $\eta(\tau) = q^{\frac{1}{24}} (q;q)_\infty$. It is a weight $\frac{1}{2}$ modular form on $\SL_2 \left( \mathbb{Z} \right)$ with multiplier $\nu_\eta$ that satisfies
\begin{equation*}
\nu_\eta^{24} = 1, \quad \nu_\eta(T) = e\left(\frac{1}{24}\right), \quad \nu_\eta (S) = e\left( -\frac{1}{8} \right),
\end{equation*}
with $S,T$ defined in \eqref{eq:2ST}.
\subsection{Harmonic Maass forms}
We follow the exposition on harmonic Maass forms from \cite{BruinierFunke2004}. Harmonic Maass forms are similar to modular forms in the sense that they are also weakly modular but instead of being holomorphic they satisfy a differential equation. 
\begin{definition}
A real-analytic function $f: \mathbb{H} \to \mathbb{C}$ is called harmonic Maass form of weight $k$ and multiplier $\nu$ on $\Gamma$, if the following conditions are satisfied:
\begin{enumerate} 
\item[(i)] $f$ is weakly modular of weight $k$ with respect to $\Gamma, \nu$ 
\item[(ii)] 
$\Delta_k f = \left( -v^2 \left( \partial_u ^2 + \partial_v ^2 \right) +ikv \left( \partial_u + i \partial_v \right) \right) f = 0.$
\item[(iii)] At each cusp $\mathfrak{a}$, there exists a positive integer $m_\mathfrak{a}$, a polynomial $P_\mathfrak{a} \in \mathbb{C}\left[ q^{-\frac{1}{m_\mathfrak{a}}} \right]$ and a constant $\varepsilon_\mathfrak{a} > 0$ such that
\begin{equation*}
\left( f|_k \sigma_\mathfrak{a} \right) (\tau) - P_\mathfrak{a}(\tau) = O\left( e^{-\varepsilon_\mathfrak{a} v } \right)
\end{equation*}
uniformly in $u$ as $v\to \infty$, where $\tau = u+iv$ and $\sigma_\mathfrak{a} \infty = \mathfrak{a}$.
\end{enumerate}
\end{definition}
The important part for us is that harmonic Maass forms decompose into
\begin{equation*}
\begin{aligned}
&f = f^+ + f^-, \quad
f^+ = \sum\limits_{n\geq n^+} c^+ (n) q^{\frac{n}{m_\infty}} , \\
&f^{-} = c^{-} (0) v^{1-k} + \sum\limits_{\substack{n \leq n^- \\ n \neq 0}} c^{-}(n) \Gamma\left(1-k, -4\pi \frac{n}{m_\infty} v \right) q^{\frac{n}{m_\infty}}.
\end{aligned}
\end{equation*}
Here $n^+, n^- \in \mathbb{Z}$ and $\Gamma(s,z)$ is the incomplete Gamma function defined by
\begin{equation}
\label{eq:2IncomplGamma}
\Gamma(s,z)
=
\int_z^\infty t^{s-1} e^{-t}\,dt
\end{equation}
for $\mathrm{Re}(s) > 0$ and $z\in \mathbb{C}$.
In this decomposition $f^+$ is the holomorphic part and $f^-$ the nonholomorphic part. It follows that if $f,g$ are two harmonic Maass forms of the same weight, group, and multiplier with equal nonholomorphic part, then $f-g$ is a weakly holomorphic modular form.
\subsection{Main results}
To state our main results, we define $\mu_a(n)$ and $ \phi_a(n)$ for $a\in \{1,2,3,4,5 \}$ by
\begin{equation}
\label{eq:2MuaPhiaDef}
\begin{aligned}
&\sum\limits_{n=0}^\infty \mu_a(n) q^n
=
\begin{aligned}
&\frac{(-1)^a q^{\frac{(11-6a)^2}{264}-\frac{1}{8}}}{(q;q)_\infty^3}
\sum_{\substack{
m,n \in \mathbb{Z}, \; \frac{2|n|}{11}<m\\
n\equiv 6a \pmod{11}
}}
\left(\frac{-4}{m}\right)
\left(\frac{12}{n}\right) 
\left(
m\operatorname{sgn}(n)-\frac{n}{6}
\right)
q^{\frac{1}{8}m^2-\frac{1}{264}n^2},
\end{aligned} 
\\[1em]
&\sum\limits_{n=0}^\infty \phi_a(n)q^n
=\begin{cases} 
 \sum\limits_{n=0}^\infty \frac{q^{11n^2}}{(q^a; q^{11})_{n+1} (q^{11-a}; q^{11})_n} &\text{if } a=1, \\
 -1 + \sum\limits_{n=0}^\infty \frac{q^{11n^2}}{(q^a; q^{11})_{n+1} (q^{11-a}; q^{11})_n} &\text{if } a=2,3,4,5.
\end{cases} \\[1em]
\end{aligned}
\end{equation}
Note that the series defining $\mu_a$ consists of only integer powers of $q$. Let $p(n)$ denote the number of partitions of $n$ and write $N_r (n) = N(r,11,n)$ where $N(r,t,n)$ counts partitions of $n$ with rank congruent to $r \pmod{t}$. We use the conventions $p(n) = N_r(n) = 0$ for $n<0$, $p(0) = N_0(0) = 1$ and $N_r(0) =0$ for $r \neq 0$.
With this notation, our main result is Theorem \ref{thm:MainThm}.
We look at the generating functions of the series and normalize. 
\begin{definition}
\label{def:MaPhiALa}
For $a \in \{1,2,3,4,5 \}$, we define $ M_a (\tau)$ by
\begin{equation}
\label{eq:2Ma}
M_a(\tau)
=q^{-\frac{(11-6a)^2}{264}}
\sum\limits_{n=0}^\infty \mu_a (n) q^n. \\
\end{equation}
Following Zagier \cite{Zag09}, we define
\begin{equation}
\label{eq:2Phi_a}
\Phi_a (\tau) 
= q^{-\frac{(11-6a)^2}{264}} \sum\limits_{n=0}^\infty \phi_a (n) q^n,
\end{equation}
and we set
\begin{equation*}
L_a(\tau) = \eta(11\tau) \left( M_a (\tau) + 2\Phi_a (\tau) \right).
\end{equation*}
\end{definition}
Zagier \cite{Zag09} introduced $\Phi_a$ as a higher order analogue of Ramanujan's mock theta functions. Garvan \cite{GarvanCBMS2022} described a construction using holomorphic projection. The holomorphic projection maps modular nonholomorphic functions to modular (or quasimodular) forms under certain assumptions. The construction uses the holomorphic projection of $\eta^3 G_2$ where $G_2$ is a specific harmonic Maass form defined in \eqref{eq:G2Decomp}. The projection maps the holomorphic part of the harmonic Maass form to itself and the projection of the nonholomorphic part leads to weighted indefinite theta series of Hecke–Rogers type. General formulas for evaluating such projections were developed by Bradley-Thrush, Garvan, Kalita, and Rolen \cite{BTGKR26}. They obtained lower order identities with this approach. We establish the modular properties directly from the indefinite theta series using the theory of Röhrig and Zwegers \cite{RoehrigZwegers2022}.
The function $L_a$ represents the left-hand side of the identities in Theorem \ref{thm:MainThm} after adding $2\phi_a$. To express the rank terms, define
\begin{equation*}
j(\mathbf{n},\tau)
=
\eta(11\tau)^{n_0}
\prod_{k=1}^{5}
\left(
q^{\frac{(11-2k)^2}{88}}
\left(
q^k,q^{11-k},q^{11};q^{11}
\right)_{\infty}
\right)^{n_k}
\end{equation*}
for $\mathbf{n}=(n_0,\ldots,n_5)\in  \mathbb{Z}^6$ where the multiple q-Pochhammer symbol is defined as
\begin{equation*}
\left(x_1,x_2, \hdots, x_r; q \right)_\infty := \prod\limits_{\ell=1}^r \left(x_\ell;q \right)_\infty.
\end{equation*}
\begin{definition}
\label{def:Ra}
Write
\begin{equation*}
j[n_1,n_2,n_3,n_4,n_5] := j((15,n_1,n_2,n_3,n_4,n_5),\tau)
\end{equation*} 
where we suppress the dependence on $\tau$ and define $R_1, \hdots, R_5$ by
\begin{equation*}
\begin{aligned}
12R_1 (\tau) :={}&
-10j[-3,-2,-1,-3,-4]
-56j[-3,-3,-3,-2,-2] 
-32j[-3,-1,-3,-3,-3]  \\
&-10j[-1,-3,-2,-3,-4] 
-10j[-2,-3,-3,-1,-4]
+22j[-5,-2,-2,-2,-2],
\\[1em]
12R_2 (\tau):={}&
10j[-4,-3,-3,-2,-1]
+56j[-2,-3,-2,-3,-3] 
-32j[-3,-3,-3,-1,-3] \\
&-10j[-4,-1,-3,-3,-2] 
-10j[-4,-2,-1,-3,-3]
+22j[-2,-5,-2,-2,-2],
\\[1em]
12R_3(\tau):={}&
10j[-3,-1,-3,-4,-2]
-56j[-2,-3,-3,-2,-3] 
-32j[-3,-3,-3,-3,-1] \\
&+10j[-3,-2,-1,-4,-3] 
+10j[-1,-3,-2,-4,-3]
+22j[-2,-2,-5,-2,-2],
\\[1em]
12R_4 (\tau):={}&
10j[-1,-4,-2,-3,-3]
-56j[-3,-2,-3,-3,-2] 
+32j[-3,-3,-1,-3,-3] \\
&+10j[-2,-4,-3,-1,-3] 
-10j[-3,-4,-3,-2,-1]
+22j[-2,-2,-2,-5,-2],
\\[1em]
12R_5 (\tau):={}&
-10j[-2,-3,-4,-1,-3]
+56j[-3,-2,-2,-3,-3] 
-32j[-1,-3,-3,-3,-3] \\
&+10j[-3,-3,-4,-2,-1] 
-10j[-3,-1,-4,-3,-2]
+22j[-2,-2,-2,-2,-5].
\end{aligned}
\end{equation*}
\end{definition}
Theorem \ref{thm:MainThm} follows from the following identity.
\begin{theorem}
\label{thm:L=R}
Let $a\in \{1,2,3,4,5 \}$. Then, for $L_a$ and $R_a$ as in Definitions \ref{def:MaPhiALa} and \ref{def:Ra}, respectively, we have
\begin{equation*}
L_a (\tau) = R_a (\tau).
\end{equation*}
\end{theorem}
\section{Proof of Theorem~\ref{thm:MainThm}}
Theorem \ref{thm:MainThm} is a consequence of Theorem \ref{thm:L=R}. For the proof, we first express $R_a$ in rank terms using identities from Borozenets \cite[Ch.~4]{Borozenets2024}. Following the notation, we define
\begin{equation*}
Q_{\ell,m}=\sum_{n=0}^{\infty}\left(N(\ell,11,11n+m)-\frac{p(11n+m)}{11}\right)q^n
\end{equation*}
for $0 \leq \ell \leq 11$ and $m\in \mathbb{N}$.
We set
\begin{equation*}
\begin{aligned}
\widetilde{R}_1
=
Q_{0,10}
+2Q_{1,10}
+2Q_{2,10},
\quad
&\widetilde{R}_2
=
Q_{0,0},
\quad
\widetilde{R}_3
=
2Q_{4,9}
+2Q_{5,9}, \\
\widetilde{R}_4
=
2Q_{5,4},
\quad
&\widetilde{R}_5
=
Q_{0,7}
+2Q_{1,7}.
\end{aligned}
\end{equation*}
We split the \(Q\)-terms into a theta part and a mock part as in \cite[Ch.~4]{Borozenets2024}:
\begin{equation}
\label{eq:2RmockTheta}
\widetilde{R}_a
=
\widetilde{R}_a^{\mathrm{th}}
+
\widetilde{R}_a^{\mathrm{mck}}.
\end{equation}
The mock part is	
\begin{equation}
\label{eq:2Rmock}
\widetilde{R}_a^{\mathrm{mck}}
=
-2q^{-b_a}\Phi_a,
\end{equation}
where
\begin{equation*}
(b_1,b_2,b_3,b_4,b_5)
=
\frac{1}{264}
(239,-1,215,95,167).
\end{equation*}
For the theta part, using the notation from \cite[Def.~2.8,2.9]{Borozenets2024}, we have
\begin{equation*}
\begin{aligned}
\widetilde{R}_1^{\mathrm{th}}
&=
\frac{1}{11}
[-56,-10,-10,-32,-10,22]_{10}, &
\widetilde{R}_2^{\mathrm{th}}
&=
\frac{1}{11}
[10,56,-32,-10,-10,22]_{0},
\\
\widetilde{R}_3^{\mathrm{th}}
&=
\frac{1}{11}
[-32,10,-56,10,10,22]_{9}, &
\widetilde{R}_4^{\mathrm{th}}
&=
\frac{1}{11}
[-10,10,10,-56,32,22]_{4},
\\
\widetilde{R}_5^{\mathrm{th}}
&=
\frac{1}{11}
[10,-32,-10,-10,56,22]_{7}.
\end{aligned}
\end{equation*}
To expand the brackets, we set
\begin{equation*}
J_m = \left( q^m ; q^m \right)_\infty , \quad P_m = \left( q^m , q^{11-m}, q^{11} ; q^{11} \right)_\infty.
\end{equation*}
For $a=2$, the expansion gives
\begin{equation}
\label{eq:2Rthexpansion}
\begin{aligned}
\widetilde{R}_2^{\mathrm{th}} 
= &\frac{J_{11}^2}{11 J_1 ^3} \left( 10 \frac{P_5^2 P_4}{P_1} + 56q^2 P_1 P_3 
 -  32q P_4^2 - 10q \frac{P_2^2 P_5}{P_1} -10q \frac{P_3^2 P_2}{P_1} + 22q \frac{P_1 P_3 P_4 P_5}{P_2 ^2} \right) .
\end{aligned}
\end{equation}
By definition
\begin{equation}
\label{eq:2jformula}
j[n_1,n_2,n_3,n_4,n_5]
=\eta(11\tau)^{15}\prod_{k=1}^{5} \left(q^{\frac{(11-2k)^2}{88} } P_k \right)^{n_k}
= q^{S(n)}J_{11}^{15}\prod_{k=1}^{5}  P_k ^{n_k},
\end{equation}
where
\begin{equation*}
S(n) = \frac{165}{24} + \sum\limits_{k=1}^5 \frac{n_k(11-2k)^2}{88}.
\end{equation*}
Using the elementary identity
\begin{equation*}
P_1 P_2 P_3 P_4 P_5 = J_1 J_{11}^4,
\end{equation*}
we deduce
\begin{equation}
\label{eq:2p1p2p3p4p5}
\frac{J_{11} ^3}{J_1 ^3} = \frac{J_{11}^{15}}{(P_1 P_2 P_3 P_4 P_5)^3}.
\end{equation}
Multiplying \eqref{eq:2Rthexpansion} by $\eta(11\tau)$ and using \eqref{eq:2jformula}, \eqref{eq:2p1p2p3p4p5}, we obtain
\begin{equation*}
\begin{aligned}
\eta(11\tau) \widetilde{R}_2^{\mathrm{th}}(\tau)
=
\frac{q^{\frac{11}{24}}}{11}
\Bigl( 
& 10q^{-S\left(\mathbf{n}^{(1)}\right)}j[n^{(1)}]
+
56q^{-S\left(\mathbf{n}^{(2)}\right)+2}j[n^{(2)}]
-
32q^{-S\left(\mathbf{n}^{(3)}\right)+1}j[n^{(3)}] \\
- 
&10q^{-S\left(\mathbf{n}^{(4)}\right)+1}j[n^{(4)}]  
-
10q^{-S\left(\mathbf{n}^{(5)}\right)+1}j[n^{(5)}]
+
22q^{-S\left(\mathbf{n}^{(6)}\right)+1}j[n^{(6)}]
\Bigr).
\end{aligned}
\end{equation*}
Here $\mathbf{n}^{(1)}, \hdots, \mathbf{n}^{(6)}$ are the five dimensional vectors that occur in the definition of $R_2$. Evaluating $S\left( \mathbf{n}^{(j)} \right)$ for the six vectors gives
\begin{equation*}
S\left( \mathbf{n}^{(1)} \right) = \frac{5}{11}, \quad
S\left( \mathbf{n}^{(2)} \right) = \frac{27}{11}, \quad
S\left( \mathbf{n}^{(3)} \right) = S\left( \mathbf{n}^{(4)} \right) = S\left( \mathbf{n}^{(5)} \right)= S\left( \mathbf{n}^{(6)} \right) = \frac{16}{11}
\end{equation*}
and we obtain
\begin{equation*}
\eta(11\tau) \widetilde{R}_2^{\mathrm{th}}(\tau) = \frac{12}{11} q^{-b_2} R_2(\tau).
\end{equation*}
The analogous calculation for the other four components yields
\begin{equation*}
\eta(11\tau) \widetilde{R}_a^{\mathrm{th}}(\tau) = \frac{12}{11} q^{-b_a} R_a (\tau).
\end{equation*}
Combining this with Theorem \ref{thm:L=R}, we obtain
\begin{equation*}
\eta(11\tau) \left( M_a(\tau) + 2\Phi_a (\tau) \right) = \frac{11}{12} \eta(11\tau) q^{b_a} \widetilde{R}_a^{\mathrm{th}}(\tau).
\end{equation*}
Substituting $\widetilde{R}_a^{\mathrm{th}}(\tau) = \widetilde{R}_a(\tau) +2 q^{-b_a} \Phi_a$ and plugging in the definitions of \eqref{eq:2Ma}, \eqref{eq:2Phi_a}, \eqref{eq:2RmockTheta} and \eqref{eq:2Rmock}, we find
\begin{equation*}
\eta(11\tau) q^{-\frac{(11-6a)^2}{264}} \sum\limits_{n=0}^\infty \left( \mu_a(n) + 2\phi_a (n) \right) q^n
= \frac{11 }{12} \eta(11\tau) \left( q^{b_a} \widetilde{R}_a + 2 q^{-\frac{(11-6a)^2}{264}} \sum\limits_{n=0} \phi_a (n) q^n \right).
\end{equation*}
Canceling $\eta(11\tau)$ and rearranging yields
\begin{equation*}
\sum\limits_{n=0}^\infty \mu_a(n) q^n
= \frac{1}{12} \left( 11 q^{b_a + \frac{(11-6a)^2}{264}} \widetilde{R}_a - 2  \sum\limits_{n=0} \phi_a (n) q^n \right).
\end{equation*}
Calculating $\left( b_a + \frac{(11-6a)^2}{264} \right)_{a=1,\hdots,5} = (1,0,1,1,2)$ and comparing coefficients yields the five identities of Theorem \ref{thm:MainThm}.
\section{Proof of Theorem \ref{thm:L=R}}
\subsection{Modularity Statements}
To prove Theorem \ref{thm:L=R}, we show that $L_a$ and $R_a$ are weakly modular with respect to some congruence subgroup. For $R_a$ this is fairly straightforward.
\begin{proposition}
\label{prop:RModularity}
Let $a \in \{1,2,3,4,5\}$ and $R_a$ as in Definition \ref{def:Ra}. Set
\begin{equation*}
m_a = \begin{cases}
4, \quad a=1, \\
5, \quad a=2, \\
3, \quad a=3, \\
9, \quad a=4, \\
1, \quad a=5. \\
\end{cases}
\end{equation*} 
Then for every $\gamma = \begin{pmatrix}
A & B \\
C & D \\
\end{pmatrix} \in \Gamma_1 (11)$ we have
\begin{equation*}
R_a(\gamma \tau)
=
e\left(\frac{m_a B}{11}\right)
(C\tau +D)
R_a(\tau).
\end{equation*}
\end{proposition}
\begin{proof}
By \cite[Thm~3.1]{GarvanSarma2024} we have
\begin{equation*}
j(\mathbf{n},\gamma \tau)
=
e\left(\frac{mB}{11}\right)
(C\tau +D)
j(\mathbf{n},\tau),
\qquad
\gamma\in\Gamma_1(11),
\end{equation*}
for $\mathbf{n} = (n_0,\hdots,n_5)$ satisfying the conditions
\begin{equation*}
\begin{aligned}
&\sum\limits_{k=0}^5 n_k = 2, \quad 
\sum\limits_{k=1}^5 k^2 n_k \equiv 2m \quad \text{(mod 11)}, \quad
n_0 + 3\sum\limits_{k=1}^5 n_k \equiv 0 \quad \text{(mod 24)}.
\end{aligned}
\end{equation*}
Checking this for each summand of $R_a$ establishes the transformation law and yields the corresponding value of $m_a$. 
\end{proof}
The main work is establishing the modularity of $L_a$. Zagier \cite{Zag09} indicated this and Garvan \cite{GarvanCBMS2022} outlined a proof using holomorphic projection. We establish the transformation law directly by completing the $\mu_a$ series using the theory of Röhrig and Zwegers \cite{RoehrigZwegers2022}. \\
Let $1 \leq a \leq 10$ and define
\begin{equation}
\label{eq:HDef}
H_a(\tau) 
:= (-1)^a \sum\limits_{\substack{m,n \in \mathbb{Z}, \; \frac{2|n|}{11} < m \\ n \equiv 6a \pmod{11}}} \left( \frac{-4}{m} \right) \left( \frac{12}{n} \right) \left( m \sgn(n) - \frac{n}{6} \right) q^{\frac{m^2}{8} - \frac{n^2}{264}}.
\end{equation}
Replacing $n$ with $-n$, we see
\begin{equation*}
H_{11-a} (\tau) = H_a (\tau), \quad 1 \leq a\leq 5.
\end{equation*}
Thus, we restrict to $1\leq a \leq 5$. It holds that
\begin{equation*}
H_a( \tau) = \eta^3(\tau) q^{-\frac{(11-6a)^2}{264}} \sum\limits_{n=0}^\infty \mu_a(n) q^n.
\end{equation*}
We use the notation
\begin{equation*}
\chi_{d} := \left( \frac{d}{\cdot} \right).
\end{equation*}
To complete $H_a$, we set $ A = \begin{psmallmatrix}
4 & 0 \\
0 & -132 
\end{psmallmatrix}$ and let $Q(x), B(x,y)$ be the quadratic and bilinear forms corresponding to A, i.e. $Q(x) = \frac{1}{2} x^T A x$ and $B(x,y) = y^T A x$. We obtain $H_a$ by the substitution $x_1 := \frac{m}{4}$ and $x_2 := \frac{n}{132}$ and thus we choose the polynomial $f(x) = 4x_1 - 22x_2$. 
Moreover, we choose the vectors
\begin{equation*}
c_1 =
\begin{pmatrix}
11\\
2
\end{pmatrix}
\qquad \text{and} \qquad
c_2 =
\begin{pmatrix}
0\\
1
\end{pmatrix}.
\end{equation*}
These vectors satisfy
\begin{equation*}
Q(c_1)=-22,
\qquad
Q(c_2)=-66,
\qquad
B(c_1,c_2)=-264<0,
\end{equation*}
and
\begin{equation*}
B(c_1,x)=11m-2n,
\qquad
B(c_2,x)=-n,
\end{equation*}
from which we deduce
\begin{equation*}
\operatorname{sgn}\bigl(B(c_1,x)\bigr)
-
\operatorname{sgn}\bigl(B(c_2,x)\bigr)
=
\begin{cases}
2 \quad \text{if  }  \displaystyle &\frac{2|n|}{11}<m \text{ and }   n,m>0,\\[6pt]
-2 \quad \text{if  }  \displaystyle &\frac{2|n|}{11}<-m \text{ and }    n,m<0,\\[6pt]
0, &\text{otherwise}.
\end{cases}
\end{equation*}
Consider the theta series
\begin{equation*}
\theta_\ell(\tau)
=
\sum_{x\in \ell+\mathbb{Z}^2}
\left(
\operatorname{sgn}\bigl(B(c_1,x)\bigr)
-
\operatorname{sgn}\bigl(B(c_2,x)\bigr)
\right)
f(x)\,q^{Q(x)}.
\end{equation*}
For $ \alpha_{r,s}=\begin{pmatrix}
\frac{r}{4}\\
\frac{s}{132}
\end{pmatrix}, $
we calculate
\begin{equation*}
\begin{aligned}
&\frac{(-1)^a}{2}
\sum_{\substack{
1\leq r \leq 4\\
1\leq s \leq 132 \\ s \equiv 6a \pmod{11}
}}
\chi_{-4}(r)\chi_{12}(s)\,
\theta_{\alpha_{r,s}}(\tau) \\
=&(-1)^a
\sum_{\substack{
m,n \in \mathbb{Z}, \; \frac{2|n|}{11}<m\\
n\equiv 6a \pmod{11}\\
n>0
}}
\chi_{-4}(m)\chi_{12}(n)
\left(m-\frac{n}{6}\right)
q^{\frac{m^2}{8}-\frac{n^2}{264}}
\\
+ &(-1)^a
\sum_{\substack{
m,n \in \mathbb{Z}, \; \frac{2|n|}{11}<-m\\
n\equiv 6a \pmod{11}\\
n<0
}}
\chi_{-4}(m)\chi_{12}(n)
\left(-m+\frac{n}{6}\right)
q^{\frac{m^2}{8}-\frac{n^2}{264}}
\\
=&(-1)^a
\sum_{\substack{
m,n \in \mathbb{Z}, \; \frac{2|n|}{11}<m\\
n\equiv 6a \pmod{11}
}}
\chi_{-4}(m)\chi_{12}(n)
\left(
m\,\operatorname{sgn}(n)-\frac{n}{6}
\right)
q^{\frac{m^2}{8}-\frac{n^2}{264}} = H_a(\tau),
\end{aligned}
\end{equation*}
where we substituted $m \to -m$ in the $n<0$ sum in the second equation and used $ \chi_{-4} (-1) = -1$.
To complete $\theta_\ell$ using the theory of \cite{RoehrigZwegers2022}, set $c = \left(c^{(1)}, c^{(2)} \right)$ and define
\begin{equation*}
p^c[f](x)
=
E\left(
\frac{B(c,x)}{\sqrt{-Q(c)}}
\right)f(x)
-
\frac{1}{2\pi}
e^{-\pi \frac{B(c,x)^2}{-Q(c)}}
\cdot \partial_c f(x),
\end{equation*}
where 
\begin{equation*}
\partial_c 
=
\frac{1}{\sqrt{-Q(c)}}
\left(
c^{(1)}\frac{\partial}{\partial x_1}
+
c^{(2)}\frac{\partial}{\partial x_2}
\right)
\end{equation*}
and
\begin{equation*}
E(x)
=
2\int_0^x e^{-\pi t^2}\,dt
=
\operatorname{sgn}(x)
-
\operatorname{sgn}(x)
\int_{x^2}^{\infty}
t^{-\frac{1}{2}}e^{-\pi t}\,dt
\end{equation*}
for $x\in \mathbb{R}$ where we set $\operatorname{sgn}(0) = 0$.
Writing $v = \mathrm{Im}(\tau)$, we obtain the completed theta series of \cite[Definition~2.2]{RoehrigZwegers2022}
\begin{equation*}
\widehat{\theta}_\ell(\tau)
=
v^{-\frac{1}{2}}
\sum_{x\in \ell+\mathbb{Z}^2}
\left(
p^{c_1}[f]\left(xv^{\frac{1}{2}}\right)
-
p^{c_2}[f]\left(xv^{\frac{1}{2}}\right)
\right)
q^{Q(x)}.
\end{equation*}
For our choice of $f$, the derivatives are
$\partial_{c_1}f=0$ and $\partial_{c_2}f=\frac{-22}{\sqrt{66}}$. Now writing this in terms of the incomplete Gamma function defined in \eqref{eq:2IncomplGamma}, we obtain
\begin{equation*}
\begin{aligned}
\widehat{\theta}_\ell(\tau)
=
\sum_{x\in \ell+\mathbb{Z}^2}
\Biggl(
&\left(
\operatorname{sgn}(B(c_1,x))
-
\operatorname{sgn}(B(c_2,x))
\right)f(x)
-\frac{1}{\sqrt{\pi}}\operatorname{sgn}(B(c_1,x))
\Gamma\left( \frac{1}{2},
\pi \frac{B(c_1,x)^2 v}{22}
\right)f(x) \\
&+ \frac{1}{\sqrt{\pi}}
\operatorname{sgn}(B(c_2,x))
\Gamma\left( \frac{1}{2},
\pi \frac{B(c_2,x)^2 v}{66}
\right) f(x)
-\frac{11}{\pi \sqrt{66v}}
e^{-\pi \frac{B(c_2,x)^2 v}{66}}
\Biggr) q^{Q(x)}.
\end{aligned}
\end{equation*}
Summing this as for the holomorphic theta series, we get
\begin{equation}
\label{eq:HhatDef}
\begin{aligned}
\widehat{H_a}(\tau)
:&=
\frac{(-1)^a}{2}
\sum_{\substack{
1\leq r \leq 4\\
1\leq s \leq 132 \\ s \equiv 6a \pmod{11}
}}
\chi_{-4}(r)\chi_{12}(s)
\widehat{\theta}_{\alpha_{r,s}}(\tau) \\
&= H_a(\tau)+T_{1,a}(\tau)+T_{2,a}(\tau)+T_{3,a}(\tau).
\end{aligned}
\end{equation}
\begin{proposition}
\label{prop:HhatEqualH}
The completion $\widehat{H_a}$ defined in \eqref{eq:HhatDef} satisfies
\begin{equation*}
\widehat{H_a}(\tau) = H_a (\tau) - (-1)^a \eta (\tau)^3 \mathcal{R}_a (\tau)
\end{equation*}
where $H_a$ is defined in \eqref{eq:HDef} and
\begin{equation*}
\mathcal{R}_a (\tau)
:=
\frac{1}{\sqrt{\pi}}\sum_{\substack{
n\equiv 6a \pmod{11}
}}
\chi_{12}(n)
\operatorname{sgn}(n)
\Gamma\left(\frac{1}{2}, \pi \frac{n^2 v}{66}\right)
q^{-\frac{n^2}{264}}.
\end{equation*}
\end{proposition}
\begin{proof}
We evaluate the three error terms $T_1,T_2,T_3$. The first one is
\begin{equation*}
\begin{aligned}
T_{1,a}(\tau)
=
-\frac{(-1)^a}{2 \sqrt{\pi}}
\sum_{\substack{m,n \in \mathbb{Z} \\ n\equiv 6a \pmod{11}}}
&\chi_{-4}(m)\chi_{12}(n)
\operatorname{sgn}(11m-2n)
 \\
\times &\Gamma\left( \frac{1}{2}, 
\frac{\pi (11m-2n)^2 v}{22}
\right)  \left(
m-\frac{n}{6}
\right)
q^{\frac{m^2}{8}-\frac{n^2}{264}}.
\end{aligned}
\end{equation*}
We substitute $d=11m-2n$ and $e=6m-n$. Since
$
\det
\begin{psmallmatrix}
11 & -2\\
6 & -1
\end{psmallmatrix}
=1,
$
this is a bijection of $\mathbb{Z}^2$ with inverse
$m=2e-d$ and $n=11e-6d$.
Thus
\begin{equation*}
\begin{aligned}
T_{1,a}(\tau)
=
-\frac{(-1)^a}{2\sqrt{\pi}}
\sum_{\substack{d,e \in \mathbb{Z} \\ d \equiv -a \pmod{11}}}
\chi_{-4}(2e-d)
\chi_{12}(11e-6d)
\operatorname{sgn}(d)\,\frac{e}{6}\, 
\Gamma\left(\frac{1}{2}, \frac{\pi d^2 v}{22}\right)
q^{\frac{e^2}{24}-\frac{d^2}{88}}.
\end{aligned}
\end{equation*}
Now under $e\mapsto -e$, we have
$
-2e-d\equiv 2e-d \pmod{4},
$
and
$
-11e-6d
\equiv
-(11e-6d)
\pmod{12}.
$
This yields
$
\chi_{-4}(-2e-d)
=
\chi_{-4}(2e-d),
$
and
$
\chi_{12}(-11e-6d)
=
\chi_{12}(11e-6d).
$
Thus the terms of $e$ and $-e$ cancel and we obtain
\begin{equation*}
T_{1,a}(\tau)=0.
\end{equation*}
Next,
\begin{equation*}
T_{3,a}(\tau)
=
-\frac{11(-1)^a}{2 \pi \sqrt{66}v^{\frac{1}{2}}}
\sum_{\substack{m,n \in \mathbb{Z} \\ n\equiv 6a \pmod{11}}}
\chi_{-4}(m)\chi_{12}(n)
e^{-\pi\frac{n^2 v}{66}} q^{\frac{m^2}{8}-\frac{n^2}{264}}
=
0
\end{equation*}
since the $m$ and $-m$ terms cancel.
It remains to evaluate
\begin{equation*}
\begin{aligned}
T_{2,a}(\tau)
=
-\frac{(-1)^a}{2\sqrt{\pi}}
\sum_{\substack{
m,n\in\mathbb{Z}\\
n\equiv 6a \pmod{11}
}}
\chi_{-4}(m)\chi_{12}(n)
\operatorname{sgn}(n) 
\Gamma\left(\frac{1}{2}, \frac{\pi n^2 v}{66}\right)
\left(m-\frac{n}{6}\right)
q^{\frac{m^2}{8}-\frac{n^2}{264}}.
\end{aligned}
\end{equation*}
Using the identities
\begin{equation*}
\eta^3(\tau)
=
\sum_{m=1}^{\infty}
\chi_{-4}(m)\,m\,q^{\frac{m^2}{8}} \quad  \text{ and } \quad
\sum_{m\in\mathbb{Z}}
\chi_{-4}(m)q^{\frac{m^2}{8}}
=
0,
\end{equation*}
we obtain
\begin{equation*}
\begin{aligned}
T_{2,a}(\tau)
=
-\frac{(-1)^a}{\sqrt{\pi}} \eta^3(\tau)
\sum_{\substack{n \in \mathbb{Z} \\ n\equiv 6a \pmod{11}}}
\chi_{12}(n)
\operatorname{sgn}(n)
\Gamma\left(\frac{1}{2}, \frac{\pi n^2 v}{66}\right)
q^{-\frac{n^2}{264}} 
=- (-1)^a \eta^3(\tau)\mathcal{R}_a(\tau),
\end{aligned}
\end{equation*}
as desired.
\end{proof}
Next we examine the transformation behavior.
\begin{lemma}
\label{lm:HHatTransformBeh}
Let
\begin{equation*}
\widehat{H} (\tau)
:=
\begin{pmatrix}
\widehat{H_1}\\
\vdots \\
\widehat{H_5}
\end{pmatrix}
(\tau).
\end{equation*}
Define the matrices $\mathcal{S}$ and $\mathcal{T}$ by
\begin{equation*}
\mathcal{S} = \left( \mathcal{S}_{a,k} \right)_{1\leq a,k \leq 5}
\text{ with }
\mathcal{S}_{a,k}:= \frac{2}{\sqrt{11}}
(-1)^{a+k}
\sin\left(\frac{6\pi ak}{11}\right),
\end{equation*}
and
\begin{equation*}
\mathcal{T}
:=
\operatorname{diag}_{1\leq a\leq 5}
\left(
e\left(\frac{4a^2}{11}-\frac{1}{3}\right)
\right).
\end{equation*}
Then the transformation law is
\begin{equation*}
\widehat{H}\left(-\frac{1}{\tau}\right)
=
\tau^2 \mathcal{S} \widehat{H}(\tau),
\qquad
\widehat{H}(\tau+1)
=
\mathcal{T} \widehat{H}(\tau).
\end{equation*}
Remark: Garvan \cite{GarvanCBMS2022} already suggested this transformation behavior.
\end{lemma}
\begin{proof}
For $\tau \to \tau+1$, \cite[Theorem~2.5]{RoehrigZwegers2022} gives 
\begin{equation*}
\widehat{H_a}(\tau+1)
=
\frac{(-1)^a}{2}
\sum_{\substack{
1\leq r \leq 4 \\
1 \leq s \leq 132 \\
s\equiv 6a \pmod{11}
}}
\chi_{-4}(r)\chi_{12}(s)
e\left(
\frac{r^2}{8}-\frac{s^2}{264}
\right)
\widehat{\theta}_{\alpha_{r,s}}(\tau).
\end{equation*}
We calculate
\begin{equation*}
\frac{r^2}{8}-\frac{s^2}{264}
\equiv
\frac{4a^2}{11}-\frac{1}{3}
\text{ mod } \mathbb{Z},
\end{equation*}
by noting $r^2 \equiv 1$ (mod $8$) and $s^2 \equiv 1$ (mod $24$) on the support of the characters. Thus 
\begin{equation*}
33r^2-s^2-96a^2 +88 \equiv 0 \text{ mod 264}.
\end{equation*}
This proves
\begin{equation*}
\widehat{H_a}(\tau+1)
=
e\left(
\frac{4a^2}{11}-\frac{1}{3}
\right)
\widehat{H_a}(\tau).
\end{equation*}
Next, for $\tau \to -\frac{1}{\tau}$, \cite[Theorem~2.5]{RoehrigZwegers2022} gives
\begin{equation*}
\begin{aligned}
\widehat{H_a}\left(-\frac{1}{\tau}\right)
&=
\frac{(-1)^a \tau^2}{2\sqrt{528}}
\sum_{\substack{
1\leq r \leq 4 \\ 
1 \leq s \leq 132 \\
s\equiv 6a \pmod{11}
}}
\sum_{\substack{
1\leq m\leq 4\\
1\leq n\leq 132
}}
\chi_{-4}(r)\chi_{12}(s)
e\left(
\frac{sn}{132}-\frac{rm}{4}
\right)
\widehat{\theta}_{\alpha_{m,n}}(\tau)
\\
&=
-\frac{i\tau^2(-1)^a}{2\sqrt{11}}
\sum_{\substack{
1\leq m \leq 4 \\
1\leq n\leq 132
}}
\chi_{-4}(m)\chi_{12}(n)
e\left(
\frac{6na}{11}
\right)
\widehat{\theta}_{\alpha_{m,n}}(\tau).
\end{aligned}
\end{equation*}
Here we use the character sums
\begin{equation*}
\begin{aligned}
\sum\limits_{1\leq r \leq 4 } \chi_{-4}(r) e\left( -\frac{rm}{4} \right) &= -2i \chi_{-4}(m), \\
\sum\limits_{\substack{
1\leq s\leq 132 \\
s\equiv  6a \pmod{11}
}} \chi_{12}(s) e\left( \frac{sn}{132} \right) &= \sqrt{12} \chi_{12}(n) e\left(\frac{6an}{11} \right).
\end{aligned}
\end{equation*}
For the second equality, write $s = 6a+11t$ and then sum over $\widetilde{s}=6a-t \pmod{12}$. 
By \cite[Theorem~2.5]{RoehrigZwegers2022}, $\widehat{\theta}_{\alpha_{m,n}} = \widehat{\theta}_{-\alpha_{m,n}}$. Thus we can pair the terms $(m,n)$ and $(-m,-n)$ to obtain
\begin{equation*}
\begin{aligned}
&\sum_{\substack{
1\leq m \leq 4\\
1\leq n \leq 132 \\
n\equiv \pm 6k \pmod{11}
}}
\chi_{-4}(m)\chi_{12}(n)
e\left(
\frac{6na}{11}
\right)
\widehat{\theta}_{\alpha_{m,n}}(\tau)
\\
=
&2i
\sum_{\substack{
1\leq m \leq 4 \\
1 \leq n \leq 132 \\
n\equiv 6k \pmod{11}
}}
\chi_{-4}(m)\chi_{12}(n)
\sin\left(
\frac{6\pi ak}{11}
\right)
\widehat{\theta}_{\alpha_{m,n}}(\tau),
\end{aligned}
\end{equation*}
and summing over $k$ we conclude
\begin{equation*}
\widehat{H_a}\left(-\frac{1}{\tau}\right)
=
\frac{2\tau^2}{\sqrt{11}}
\sum_{k=1}^{5}
(-1)^{a+k}
\sin\left(
\frac{6\pi ak}{11}
\right)
\widehat{H_k}(\tau),
\end{equation*}
as claimed.
\end{proof}
We now describe the transformation behavior on a suitable congruence subgroup such that we obtain modularity in each of the five components. Set $K:= \eta^8 \widehat{H}$ and let $\rho_0$ be the representation corresponding to the transformation law of $K$, i.e. the representation which is defined on generators as
\begin{equation*}
\label{def:rho0}
\rho_0(S) = \mathcal{S}, \quad \rho_0 (T) = e\left( \frac{1}{3} \right) \mathcal{T}
\end{equation*}
where
$S,T$ are the standard generators of $\SL_2 \left( \mathbb{Z} \right)$ defined in \eqref{eq:2ST}.
\begin{lemma}
\label{lm:RhoMod11}
Let $\rho_0$ be the representation of the transformation law of $K$, then in particular it is a representation of $\SL_2\left( \mathbb{F}_{11} \right)$.
\end{lemma}
\begin{proof}
We realize $\rho_0$ as the restriction of a finite Weil representation. The construction in \cite[Ch.~2,3]{Candelori2023Minimal} describes representations of $\SL_2\left( \mathbb{F}_{11} \right)$ given a quadratic form. In our case we take $Q(x) = \frac{4x^2}{11}$ with bilinear form $B(x,y) = \frac{8xy}{11}$. Then the following is a representation on an $11$-dimensional vector space with basis $\delta_0,\hdots,\delta_{10}$:
\begin{equation*}
\begin{aligned}
&\rho (S ) = \frac{1}{i\sqrt{11}}
\begin{pmatrix}
1 & \begin{matrix}
    1 & \cdots & 1
    \end{matrix} \\
\begin{matrix}
    1 \\ \vdots \\ 1
    \end{matrix} & e \left( -B(j,\ell) \right)
\end{pmatrix}_{1\leq j,\ell \leq 10}, \\
&\rho (T ) = 
\begin{pmatrix}
1 & \begin{matrix}
    
    \end{matrix} \\
\begin{matrix}
    
    \end{matrix} & e \left( Q(j)\right)
\end{pmatrix}_{1\leq j \leq 10}.
\end{aligned}
\end{equation*}
Restricting this representation to the $5$-dimensional subspace with basis $\{(-1)^a (\delta_a - \delta_{-a}) \mid 1 \leq a \leq 5 \}$, we get precisely $\rho(S) = \mathcal{S}$ and $\rho(T) = e\left( \frac{1}{3} \right) \mathcal{T}$ thus proving  this is a representation of $\SL_2\left( \mathbb{F}_{11} \right)$. 
\end{proof}
Using this fact, we now establish the modularity of each component of $\widehat{H}$ by restricting to a suitable congruence subgroup.
\begin{proposition}
For $\gamma \in \Gamma_1 (11)$ and $\widehat{H}_a$ defined in \eqref{eq:HhatDef}, we have
\begin{equation*}
\widehat{H_a}(\gamma\tau)
=
(C\tau+D)^2
\nu_{\eta}(\gamma)^{16} e \left(
\frac{4Ba^2}{11} 
\right)
\widehat{H_a}(\tau),
\qquad
\gamma=
\begin{pmatrix}
A&B\\
C&D
\end{pmatrix},
\end{equation*}
where $\nu_{\eta}$ is the multiplier of $\eta$.
\end{proposition}
\begin{proof}
By Lemma \ref{lm:RhoMod11} the representation corresponding to the transformation law of $K = \eta^8 \widehat{H}$ factors modulo 11. For $\gamma = \begin{pmatrix}
A & B \\
C & D \\
\end{pmatrix} \in \Gamma_1(11)$ we have $\gamma = T^B$ (mod $11$) and thus
\begin{equation*}
K_a (\gamma\tau)
=
(C\tau+D)^6
e \left(
\frac{4Ba^2}{11} 
\right)
K_a(\tau),
\qquad
\gamma=
\begin{pmatrix}
A&B\\
C&D
\end{pmatrix}.
\end{equation*}
Dividing by $\eta^8$ proves the claim.
\end{proof}
\begin{corollary}
\label{cor:M2Transf}
Set
$\widehat{M}_a(\tau)
:=
\frac{\widehat{H}_a (\tau)}{\eta^3(\tau)}$ and $\gamma\in \Gamma_1 (11)$, then
\begin{equation*}
\widehat{M}_a(\gamma\tau)
=
(C\tau+D)^{\frac{1}{2}}
\nu_{\eta}^{13}(\gamma)
e\left(\frac{4Ba^2}{11}\right)
\widehat{M}_a(\tau).
\end{equation*}
\end{corollary}
It remains completing $\Phi_a$.
Bringmann and Ono \cite[Section 3.2]{BO10} constructed a weight $\frac{1}{2}$ harmonic Maass form $G_2 \left( \frac{a}{c} ; \tau \right)$. Garvan \cite[Section 3]{Garvan2019} corrected the definitions by adding a missing term in the cases $0 < \frac{a}{c} < \frac{1}{6}$ and $\frac{5}{6} < \frac{a}{c} < 1$. We specialize to $c = 11$ and rescale by $\tau \to 11\tau$. Then, its decomposition into holomorphic and nonholomorphic parts is
\begin{equation}
\label{eq:G2Decomp}
G_{2} \left( \frac{a}{11}; 11\tau \right)
= 2 \Phi_a(\tau) + G_2^{-}\left(\frac{a}{11};11\tau\right),
\end{equation}
where the nonholomorphic part $G_2^{-}$ is given by 
\begin{equation*}
G_2^{-}\left(\frac{a}{11};11\tau\right)
=
-\frac{i(-1)^a}{2\sqrt{33}}
\sum_{\substack{
n\equiv 6a \text{ mod } 11
}}
n\chi_{12}(n)
\int_{-\overline{\tau}}^{i\infty}
\frac{
e^{\frac{2\pi i n^2w}{264}}
}{
\sqrt{-i(\tau+w)}
}
\,dw.
\end{equation*}
Substituting $w=-u+it$, we get
\begin{equation}
\label{eq:G2-Formula}
\begin{aligned}
G_2^{-}\left(\frac{a}{11};11\tau\right)
&=
\frac{(-1)^a}{2\sqrt{33}}
\sum_{\substack{
n\equiv 6a \text{ mod } 11
}}
n\chi_{12}(n)
e^{-\frac{2\pi i n^2 u}{264}}
\int_v^\infty
\frac{
e^{-\frac{2\pi n^2t}{264}}
}{
\sqrt{t+v}
}
\,dt
\\
&=
\frac{(-1)^a}{2\sqrt{33}}
\sum_{\substack{
n\equiv 6a \text{ mod } 11
}}
n\chi_{12}(n)
q^{-\frac{n^2}{264}}
\int_{2v}^\infty
\frac{
e^{-\frac{2\pi n^2t}{264}}
}{
\sqrt{t}
}
\,dt \\
&=
\frac{(-1)^a}{2\sqrt{33}}
\sum_{\substack{
n\equiv 6a \text{ mod } 11
}}
n\chi_{12}(n)
q^{-\frac{n^2}{264}}
\frac{\sqrt{132}}{|n|}
\int_{\frac{n^2 v}{66}}^\infty
\frac{e^{-\pi t}}{\sqrt{t}}
\,dt
\\
&=
\frac{(-1)^a}{\sqrt{\pi}} \sum_{\substack{
n\equiv 6a \text{ mod } 11
}}
\chi_{12}(n)
\operatorname{sgn}(n)
\Gamma\left(\frac{1}{2}, \frac{\pi n^2 v}{66}\right)
q^{-\frac{n^2}{264}}
\\
&=
(-1)^a \mathcal{R}_a(\tau).
\end{aligned}
\end{equation}
Next we examine the multiplier of $G_2$. 
\begin{lemma}
\label{lm:G2Transf}
Let $G_2$ be as in \cite{Garvan2019} and $\gamma = \begin{pmatrix}
A & B \\
C & D \\
\end{pmatrix} \in \Gamma(11)$, then
\begin{equation*}
G_2\left( \frac{a}{11} ; 11 \gamma \tau \right) 
= \left(C\tau + D \right)^{\frac{1}{2}} \nu_{\eta}(\gamma)^{13} G_2 \left( \frac{a}{11}; 11\tau \right) .
\end{equation*}
\end{lemma}
\begin{proof}
Let
\begin{equation}
\label{eq:F2Def}
F_2\left(\frac{a}{11}; \tau \right)
=
\eta(\tau)\,
G_2\left(\frac{a}{11};\tau \right).
\end{equation}
By \cite[Cor.~4.3]{Garvan2019}, $F_2\left(\frac{a}{11}; 121\tau \right)$ is modular on the group $\Gamma_0 (121) \cap \Gamma_1(11)$ with trivial multiplier. 
Setting
\begin{equation*}
P(\tau)
:=
G_2\left(\frac{a}{11};121 \tau \right),
\end{equation*}
we obtain
\begin{equation*}
F_2\left(\frac{a}{11}; 121 \tau \right)
=
\eta(121 \tau)P(\tau).
\end{equation*}
For $\gamma\in \Gamma_0 (121) \cap \Gamma_1 (11)$ the transformation law of $F_2$ yields
\begin{equation*}
\eta(121 \gamma \tau)P(\gamma \tau)
=
(C\tau +D) \eta(121 \tau)P(\tau)
\end{equation*}
and we set
\begin{equation*}
\widetilde{\gamma}
=
\begin{pmatrix}
A & 121B\\
\frac{C}{121} & D
\end{pmatrix}
\in \operatorname{SL}_2(\mathbb{Z}).
\end{equation*}
The matrix $\widetilde{\gamma}$ satisfies
\begin{equation*}
121 \gamma \tau
=
\widetilde{\gamma}(121 \tau),
\end{equation*}
and we obtain
\begin{equation*}
\eta(121 \gamma \tau)
=
\nu_{\eta}(\widetilde{\gamma})
(C\tau +D)^{\frac{1}{2}}
\eta(121 \tau ).
\end{equation*}
Thus, we obtain the transformation law for $P$, namely
\begin{equation*}
P(\gamma \tau)
=
\nu_{\eta}(\widetilde{\gamma})^{-1}
(C\tau +D)^{\frac{1}{2}}
P(\tau).
\end{equation*}
We rescale the input argument by setting
\begin{equation*}
\widetilde{P}(\tau)
:=
G_2\left(\frac{a}{11};11 \tau \right) = P\left( \frac{\tau}{11} \right).
\end{equation*}
Then, for $\gamma\in \Gamma(11)$,
\begin{equation}
\label{eq:PTildeFinalTrans}
\widetilde{P}(\gamma \tau)
=
\nu_{\eta}(\gamma')^{-1}
(C\tau +D)^{\frac{1}{2}}
\widetilde{P}(\tau),
\end{equation}
where
\begin{equation*}
\gamma '
=
\begin{pmatrix}
A & 11B\\
\frac{C}{11} & D
\end{pmatrix}.
\end{equation*}
To identify the multiplier, we consider
\begin{equation*}
f(\tau)
=
\frac{\eta(11 \tau)}{\eta(\tau)^{11}}.
\end{equation*}
This has transformation law
\begin{equation}
\label{eq:4feq1}
f(\gamma \tau)
=
\nu_{\eta}(\gamma)^{-11}
\nu_{\eta}(\gamma')
(C\tau +D)^{-5}
f(\tau).
\end{equation}
A classical theorem on eta quotients (see \cite[Thm.~1.64]{Ono04}) states that $g(\tau) = \prod_{\delta | N} \eta(\delta \tau)^{r_\delta}$ with $k = \frac{1}{2} \sum\limits_{\delta | N} r_\delta \in \mathbb{Z}$ and the properties
\begin{equation*}
\sum\limits_{\delta | N}\delta r_\delta \equiv 0 \pmod{24}, \quad
\sum\limits_{\delta | N} \frac{N}{\delta} r_\delta \equiv 0 \pmod{24},
\end{equation*}
satisfies
\begin{equation*}
g\left( \gamma \tau \right) = \left( \frac{(-1)^k s}{D} \right) (C\tau + D)^k g(\tau)
\end{equation*}
for all $\gamma =  \begin{psmallmatrix}
A & B \\
C & D \\ \end{psmallmatrix} \in \Gamma_0 (N) $ where $s := \prod_{\delta | N} \delta^{r_\delta}$. Now applying this to $f$ with $N=11, r_1 = -11, r_{11} = 1$ gives $k=-5,s=11$ and we obtain
\begin{equation*}
f(\gamma \tau)
=
\left(\frac{-11}{D}\right)(C\tau+D)^{-5}f(\tau).
\end{equation*}
On $\Gamma(11)$ the character is trivial, so
\begin{equation}
\label{eq:4feq2}
f(\gamma \tau)
=
(C\tau+D)^{-5}f(\tau)
\end{equation}
and we conclude
\begin{equation*}
\nu_{\eta}(\gamma')
=
\nu_{\eta}(\gamma)^{11}
=
\nu_{\eta}(\gamma)^{-13}
\end{equation*}
by comparing \eqref{eq:4feq1} and \eqref{eq:4feq2}.
Plugging this into \eqref{eq:PTildeFinalTrans} yields the claim.
\end{proof}
On $\Gamma(11)$ the multipliers of $G_2$ and $\widehat{M}_a$ agree since 
\begin{equation*}
e\left(\frac{4Ba^2}{11}\right)=1,
\qquad
B\equiv 0 \text{ mod } 11.
\end{equation*}
We can now prove the transformation law of $L_a(\tau)$.
\begin{proposition}
\label{prop:LaModularity}
Let $a\in \{1,2,3,4,5\}$, $L_a(\tau)$ as in Definition \ref{def:MaPhiALa} and $\gamma \in \Gamma_1 (11)$. Then
\begin{equation*}
L_a(\gamma \tau) = \left(C\tau + D\right)  e\left( \frac{4Ba^2}{11} \right) L_a(\tau).
\end{equation*}
\end{proposition}
\begin{proof}
We have
\begin{equation*}
G_2 \left(\frac{a}{11};11\tau\right)
=
2\Phi_a(\tau)
+
(-1)^a \mathcal{R}_a(\tau),
\end{equation*}
and by definition 
\begin{equation*}
L_a(\tau) = \frac{\eta(11\tau) H_a(\tau)}{\eta^3(\tau)} +
2 \eta(11\tau) \Phi_a(\tau).
\end{equation*}
Using Proposition \ref{prop:HhatEqualH}, \eqref{eq:G2Decomp} and \eqref{eq:G2-Formula}, the $\mathcal{R}_a$-terms cancel and we obtain
\begin{equation}
\label{eq:LDecomp}
L_a(\tau) = \eta(11\tau) \widehat{M}_a (\tau) + \eta(11\tau) G_2 \left( \frac{a}{11} ; 11\tau \right).
\end{equation}
For $\gamma\in \Gamma(11)$, Corollary \ref{cor:M2Transf} and Lemma \ref{lm:G2Transf} give
\begin{equation*}
L_a(\gamma \tau) = \left(C\tau + D\right) L_a(\tau).
\end{equation*}
By the Fourier series we can extend the modularity to $  \Gamma_1(11)$ since 
\begin{equation*}
L_a(\tau + 1) = e\left( \frac{4a^2}{11} \right) L_a(\tau)
\end{equation*}
and $\Gamma_1 (11) / \Gamma(11)$ is generated by $T$.
\end{proof}
\subsection{Orders at the cusps}
The functions $L_a$ and $R_a$ transform with same weight and multiplier on the group $\Gamma_1(11)$. The next step is bounding their orders at the cusps. The cusps and widths are given in Lemma \ref{lm:Gamma11Cusps} and we defined $\mathrm{ord}$ and $\mathrm{ORD}$ in \eqref{eq:ORDord}.
We write $\mathrm{ord}_{\mathrm{holo}} (f;\mathfrak{b})$ for the order of the holomorphic part of $f$ at the cusp $\mathfrak{b}$ which we use for our functions $F_2$ and $\widehat{M}$ since we know that the nonholomorphic parts cancel after the action of any scaling matrix via the slash operator. We define $\mathrm{ORD}_{\mathrm{holo}}$ analogously. \\
For $R_a$, \cite[Prop.~7.4]{GarvanSarma2024} yields
\begin{equation*}
\mathrm{ORD}\left( R_a ; \mathfrak{b} \right) \geq \begin{cases}
-1 \; \text{if} \; \mathfrak{b} \in \left\{ 0,\frac{1}{2}, \frac{1}{3}, \frac{1}{4}, \frac{1}{5} \right\}, \\
\frac{4}{11} \; \text{if} \; \mathfrak{b} \in \left\{\infty, \frac{2}{11}, \frac{3}{11}, \frac{4}{11}, \frac{5}{11} \right\}.
\end{cases}
\end{equation*}
For $L_a$, we use \eqref{eq:LDecomp} which reads
\begin{equation*}
\begin{aligned}
L_a(\tau)
&=
\eta(11\tau)\widehat{M}_a(\tau)
+
\eta(11\tau)
G_2\left(\frac{a}{11};11\tau \right)
\\
&=
\eta(11\tau)\widehat{M}_a(\tau)+F_2\left(\frac{a}{11}; 11\tau \right),
\end{aligned}
\end{equation*}
with $F_2$ as in \eqref{eq:F2Def}.
The term $\eta(11\tau)\widehat{M}_a(\tau)$ is a component of the
vector-valued modular function $\eta(11\tau)\widehat{M}$. The action of any scaling matrix via the slash operator results in some linear combination of the $\widehat{M}_a$. At $\infty$ we have
\begin{equation*}
\mathrm{ord}_{\mathrm{holo}}
(\widehat M_1,\ldots,\widehat M_5; \infty)
=
\frac1{264}(-25,-1,215,95,167)
\end{equation*}
by calculating the lowest order of $q$ in the given series. Thus accounting for the cusp widths we obtain
\begin{equation*}
\mathrm{ORD}_{\mathrm{holo}} \left( \widehat{M}_a ; \mathfrak{b} \right) \geq \begin{cases}
-\frac{25}{24}\; \text{if} \; \mathfrak{b} \in \left\{ 0,\frac{1}{2,} \frac{1}{3}, \frac{1}{4}, \frac{1}{5} \right\}, \\
-\frac{25}{264}\; \text{if} \;\mathfrak{b} \in \left\{\infty, \frac{2}{11}, \frac{3}{11}, \frac{4}{11}, \frac{5}{11} \right\}.
\end{cases}
\end{equation*} 
The cusp orders of $\eta(11\tau)$ are
\begin{equation*}
\mathrm{ORD}\left( \eta(11\tau) ; \mathfrak{b} \right) = \begin{cases}
\frac{1}{24}\; \text{if} \; \mathfrak{b} \in \left\{ 0,\frac{1}{2}, \frac{1}{3}, \frac{1}{4}, \frac{1}{5} \right\}, \\
\frac{11}{24}\; \text{if} \; \mathfrak{b} \in \left\{\infty, \frac{2}{11}, \frac{3}{11}, \frac{4}{11}, \frac{5}{11} \right\}.
\end{cases}
\end{equation*} 
Combining both yields
\begin{equation*}
\mathrm{ORD}_{\mathrm{holo}} \left( \eta(11\tau)\widehat{M}_a ; \mathfrak{b} \right) \geq \begin{cases}
-1\; \text{if} \; \mathfrak{b} \in \left\{ 0,\frac{1}{2}, \frac{1}{3}, \frac{1}{4}, \frac{1}{5} \right\}, \\
\frac{4}{11}\; \text{if} \; \mathfrak{b} \in \left\{\infty, \frac{2}{11}, \frac{3}{11}, \frac{4}{11}, \frac{5}{11} \right\}.
\end{cases}
\end{equation*}
For $F_2\left(\frac{a}{11};11\tau \right)$ the proof of \cite[Thm.~6.1]{GarvanSarma2024} shows
\begin{equation*}
\mathrm{ORD}_{\mathrm{holo}} \left( F_2\left(\frac{a}{11};11\tau \right) ; \mathfrak{b} \right) \geq \begin{cases}
0\;\text{if} \;\mathfrak{b} \in \left\{ 0,\frac{1}{2}, \frac{1}{3}, \frac{1}{4}, \frac{1}{5} \right\}, \\
\frac{4}{11}\;\text{if} \; \mathfrak{b} \in \left\{\infty, \frac{2}{11}, \frac{3}{11}, \frac{4}{11}, \frac{5}{11} \right\}.
\end{cases}
\end{equation*}
Combining yields the same lower bounds for $L_a$ as for $R_a$.
\subsection{Conclusion}
\begin{proof}[Proof of Theorem~\ref{thm:L=R}]
Set $D_a(\tau) = R_a(\tau)-L_a(\tau)$ and suppose $D_a$ is not identically $0$. By Propositions \ref{prop:RModularity} and \ref{prop:LaModularity} it is weakly modular of weight 1 on the group $\Gamma_1(11)$ for a certain multiplier. The valence formula (Theorem \ref{thm:valenceFormula}) gives
\begin{equation*}
\sum\limits_{\tau \in \Gamma_1(11) \backslash \mathbb{H}} \mathrm{ord}_{\tau}(D_a) + \sum\limits_{\mathfrak{b}} \mathrm{ORD}(D_a;\mathfrak{b}) = 5.
\end{equation*}
Using the lower bounds at the cusps from Section 4 we obtain
\begin{equation*}
\mathrm{ORD}_\infty  (D_a) \leq 5 + 5 - \frac{16}{11} = \frac{94}{11}.
\end{equation*}
The transformation $D_a(\tau+1) = e\left(\frac{4a^2}{11} \right) D_a(\tau)$ together with the lower bound of the order at $\infty$ from Section 4 yields
\begin{equation*}
D_a(\tau) = q^{\frac{m_a}{11}} \sum\limits_{n = 0}^\infty d_{a,n} q^n
\end{equation*}
with $m_a$ defined in Proposition \ref{prop:RModularity}.
Thus we get a contradiction if $d_{a,0},\hdots,d_{a,8}$ vanish since
\begin{equation*}
\mathrm{ORD}_\infty (D_a) \geq 9 + \frac{m_a}{11} > \frac{94}{11}
\end{equation*}
in this case.
We saw in the proof of Theorem \ref{thm:MainThm} that the vanishing of $d_{a,0},\hdots, d_{a,8}$ is equivalent to the identities of Theorem \ref{thm:MainThm} holding for $n = 0,\hdots, 8$ if $a=1,2,3$ and $n=0,\hdots,9$ for $a=4,5$. We provide a list of values in the appendix A. 
\end{proof}
\newpage
\appendix
\section{Tables of values}
To calculate $\mu_a$ we notice that $\frac{2|n|}{11} < m$ implies $\frac{m^2}{8}-\frac{n^2}{264} > \frac{m^2}{96}$ so to calculate one specified coefficient one has to check finitely many pairs $(n,m)$. The partition numbers are taken from the
OEIS A000041 \cite{OEIS-A000041}, while the Dyson rank values
modulo 11 are obtained from OEIS A063995 \cite{OEIS-A063995}
by grouping ranks into residue classes.
\renewcommand{\arraystretch}{1.5}
\begin{table}[H]
  \centering
  \small
  \setlength{\tabcolsep}{5pt}
  $\displaystyle 12\mu_1(n) = 11N_0(11n-1) + 22N_1(11n-1) + 22N_2(11n-1) - 5p(11n-1) - 2\phi_1(n)$\\[1em]
  \begin{tabular}{rrrrrrr}
    \toprule
    $n$ &  $p(11n-1)$ & $N_0(11n-1)$ & $N_1(11n-1)$ & $N_2(11n-1)$ & $\phi_1(n)$ & $ \mu_1(n) $\\
    \midrule
    0 &  0 & 0 & 0 & 0 & 1 & $-\frac{1}{6} $ \\
    1 &  42 & 4 & 5 & 4 & 1 & $\frac{5}{2} $ \\
    2 & 792 &  76 & 74 & 74 & 1 & $\frac{65}{6} $ \\
    3 & 8,349 & 767 & 768 & 762 & 1 & $\frac{175}{6} $\\
    4 & 63,261 & 5,775 & 5,769 & 5,762 & 1 & $75 $\\
    5 & 386,155 & 35,155 & 35,150 & 35,125 & 1 & $\frac{989}{6} $\\
    6 &  2,012,558 & 183,070 & 183,049 & 183,007 & 1 & $\frac{2105}{6} $\\
    7 & 9,289,091 & 844,675 & 844,647 & 844,549 & 1 & $690 $\\
    8 & 38,887,673 & 3,535,657 & 3,535,583 & 3,535,417 & 1 & $\frac{3965}{3} $\\
    \bottomrule
  \end{tabular}
  \caption{Values for $\mu_1(n)$.}
  \label{tab:mu1}
\end{table}

\begin{table}[H]
  \centering
  \small
  \setlength{\tabcolsep}{5pt}
  $\displaystyle 12\mu_2(n) = 11N_0(11n) - p(11n) - 2\phi_2(n)$\\[1em]
  \begin{tabular}{rrrrrr}
    \toprule
    $n$ & $p(11n)$ & $N_0(11n)$ & $\phi_2(n)$ & $\mu_2(n)$ \\
    \midrule
    0 &  1 & 1 & 0 & $\frac{5}{6}$ \\
    1 &  56 & 6 & 0 & $\frac{5}{6}$ \\
    2 &  1,002 & 94 & 1 & $\frac{5}{2}$ \\
    3 &  10,143 & 933 & 0 & 10 \\
    4 &  75,175 & 6,857 & 1 & $\frac{125}{6}$ \\
    5 &  451,276 & 41,082 & 0 & $\frac{313}{6}$ \\
    6 &  2,323,520 & 211,342 & 1 & $\frac{310}{3}$ \\
    7 &  10,619,863 & 965,673 & 0 & $\frac{635}{3}$ \\
    8 &  44,108,109 & 4,010,257 & 1 & 393 \\
    \bottomrule
  \end{tabular}
  \caption{Values for $\mu_2(n)$.}
  \label{tab:mu2}
\end{table}

\begin{table}[H]
  \centering
  \small
  \setlength{\tabcolsep}{5pt}
  $\displaystyle 12\mu_3(n) = 22N_4(11n-2) + 22N_5(11n-2) - 4p(11n-2) - 2\phi_3(n)$\\[1em]
  \begin{tabular}{rrrrrrr}
    \toprule
    $n$ & $p(11n-2)$ & $N_4(11n-2)$ & $N_5(11n-2)$ & $\phi_3(n)$ & $\mu_3(n)$ \\
    \midrule
    0 &  0 & 0 & 0 & 0 & 0 \\
    1 &  30 & 2 & 2 & 0 & $-\frac{8}{3}$ \\
    2 &  627 & 55 & 54 & 0 & $-\frac{55}{6}$ \\
    3 &  6,842 & 616 & 614 & 1 & $-\frac{155}{6}$ \\
    4 &  53,174 & 4,819 & 4,814 & 0 & $-\frac{385}{6}$ \\
    5 &  329,931 & 29,963 & 29,947 & 0 & $-142$ \\
    6 &  1,741,630 & 158,262 & 158,233 & 1 & $-\frac{908}{3}$ \\
    7 &  8,118,264 & 737,892 & 737,829 & 0 & $-\frac{1199}{2}$ \\
    8 &  34,262,962 & 3,114,560 & 3,114,444 & 0 & $-\frac{3440}{3}$ \\
    \bottomrule
  \end{tabular}
  \caption{Values for $\mu_3(n)$.}
  \label{tab:mu3}
\end{table}

\begin{table}[H]
  \centering
  \small
  \setlength{\tabcolsep}{5pt}
  $\displaystyle 12\mu_4(n) = 22N_5(11n-7) - 2p(11n-7) - 2\phi_4(n)$\\[1em]
  \begin{tabular}{rrrrrr}
    \toprule
    $n$ &  $p(11n-7)$ & $N_5(11n-7)$ & $\phi_4(n)$ & $\mu_4(n)$ \\
    \midrule
    0 &  0 & 0 & 0 & 0 \\
    1 &  5 & 0 & 0 & $-\frac{5}{6}$ \\
    2 &  176 & 14 & 0 & $-\frac{11}{3}$ \\
    3 &  2,436 & 216 & 0 & $-10$ \\
    4 &  21,637 & 1,953 & 1 & $-\frac{155}{6}$ \\
    5 &  147,273 & 13,356 & 0 & $-\frac{119}{2}$ \\
    6 &  831,820 & 75,549 & 0 & $-\frac{781}{6}$ \\
    7 &  4,087,968 & 371,491 & 0 & $-\frac{1567}{6}$ \\
    8 &  18,004,327 & 1,636,478 & 1 & $-\frac{1535}{3}$ \\
    9 &  72,533,807 & 6,593,462 & 0 & $-\frac{5725}{6}$ \\
    \bottomrule
  \end{tabular}
  \caption{Values for $\mu_4(n)$.}
  \label{tab:mu4}
\end{table}

\begin{table}[H]
  \centering
  \small
  \setlength{\tabcolsep}{5pt}
  $\displaystyle 12\mu_5(n) = 11N_0(11n-15) + 22N_1(11n-15) - 3p(11n-15) - 2\phi_5(n)$\\[1em]
  \begin{tabular}{rrrrrrr}
    \toprule
    $n$ & $p(11n-15)$ & $N_0(11n-15)$ & $N_1(11n-15)$ & $\phi_5(n)$ & $\mu_5(n)$ \\
    \midrule
    0 &  0 & 0 & 0 & 0 & 0 \\
    1 &  0 & 0 & 0 & 0 & 0 \\
    2 &  15 & 3 & 1 & 0 & $\frac{5}{6}$ \\
    3 &  385 & 37 & 37 & 0 & $\frac{11}{2}$ \\
    4 &  4,565 & 423 & 420 & 0 & $\frac{33}{2}$ \\
    5 &  37,338 & 3,412 & 3,410 & 1 & $\frac{134}{3}$ \\
    6 &  239,943 & 21,857 & 21,846 & 0 & $\frac{605}{6}$ \\
    7 &  1,300,156 & 118,282 & 118,273 & 0 & 220 \\
    8 &  6,185,689 & 562,519 & 562,482 & 0 & $\frac{2623}{6}$ \\
    9 &  26,543,660 & 2,413,402 & 2,413,353 & 0 & $\frac{2552}{3}$ \\
    \bottomrule
  \end{tabular}
  \caption{Values for $\mu_5(n)$.}
  \label{tab:mu5}
\end{table}

\bibliography{literature}
\end{document}